\documentclass[12pt,letterpaper,twoside,leqno]{amsart}
\usepackage{amsmath,amssymb}
\usepackage[centering,textwidth=412pt,textheight=618pt,
            headheight=12pt,headsep=14pt,footskip=25pt]{geometry}
\usepackage{microtype}
\usepackage{needspace}
\usepackage{xcolor}
\definecolor{CrossRef}{HTML}{164F83}
\definecolor{SourceLink}{HTML}{174F72}
\usepackage[bookmarksnumbered,colorlinks=true,linkcolor=CrossRef,
            citecolor=CrossRef,urlcolor=SourceLink]{hyperref}
\newcommand{\paperauthor}{Linwei Zhang}
\author{\paperauthor}
\hypersetup{pdfauthor={\paperauthor},
 pdftitle={A Numerical Vanishing Theorem for Nef Vector Bundles},
 pdfsubject={Numerical dimensions, Du Bois complexes and Nakano vanishing}}
\newcommand{\CC}{\mathbb C}
\newcommand{\QQ}{\mathbb Q}
\newcommand{\PP}{\mathbb P}
\newcommand{\HH}{\mathbb H}
\newcommand{\OO}{\mathcal O}
\newcommand{\DB}{\underline{\Omega}}
\newcommand{\LL}{\mathbf L}
\newcommand{\RR}{\mathbf R}
\newcommand{\red}{\mathrm{red}}
\newcommand{\codim}{\operatorname{codim}}
\newcommand{\Supp}{\operatorname{Supp}}
\newcommand{\Sing}{\operatorname{Sing}}
\newcommand{\Pic}{\operatorname{Pic}}
\newcommand{\pr}{\operatorname{pr}}
\newcommand{\Sym}{\operatorname{Sym}}
\newcommand{\Gr}{\operatorname{Gr}}
\newcommand{\Bplus}{\mathbf B_+}
\newcommand{\arxiv}[1]{\href{https://arxiv.org/abs/#1}{arXiv:#1}}
\newcommand{\numer}{\mathrm{num}}
\numberwithin{equation}{section}
\newtheorem{theorem}{Theorem}[section]
\newtheorem{corollary}[theorem]{Corollary}
\newtheorem{proposition}[theorem]{Proposition}
\newtheorem{lemma}[theorem]{Lemma}
\theoremstyle{definition}
\newtheorem{example}[theorem]{Example}
\newtheorem{remark}[theorem]{Remark}
\newcommand{\reserveheading}{\needspace{4.5\baselineskip}}
\AddToHook{env/theorem/before}{\reserveheading}
\AddToHook{env/lemma/before}{\reserveheading}
\AddToHook{env/proposition/before}{\reserveheading}
\AddToHook{env/corollary/before}{\reserveheading}
\AddToHook{env/example/before}{\reserveheading}

\begin{document}
\thispagestyle{plain}
\markboth{}{}
\begin{center}
{\Large\bfseries A Numerical Vanishing Theorem\\ for Nef Vector Bundles\par}
\medskip
{\large\normalfont\paperauthor\par}
\end{center}

\medskip
\begin{abstract}
Let $E$ be a nef vector bundle on a smooth complex projective
variety $X$, and put $L=\OO_{\PP_X(E)}(1)$. We prove that
$H^q(X,\Omega_X^p\otimes E)=0$ if
$\nu(L|_V)>2\dim V-p-q$ for every irreducible subvariety $V$
of $\PP_X(E)$ of dimension at least $\max\{p,q\}$.
We deduce this from a vanishing theorem for the graded pieces
of the Du Bois complex. We give examples showing that none of
the dimensions in the hypothesis can be omitted in general.
For nef line bundles on smooth complex projective varieties,
our result answers the question of Esnault and Viehweg on
replacing $b$-ampleness and Iitaka dimension by numerical
conditions.
\end{abstract}
\par\medskip\box\abstractbox

\section*{Introduction}

Let $X$ be a smooth complex projective variety of dimension $m$,
and let $E$ be a vector bundle of rank $n\ge1$ on $X$. We denote by
$\pi:Y=\PP_X(E)\longrightarrow X$ the projective bundle of
one-dimensional quotients of $E$, and put
\[
             L=\OO_Y(1),\qquad N=\dim Y=m+n-1.
\]
Recall that $E$ is nef if and only if $L$ is nef. In this case,
for every irreducible closed subvariety $V$ of $Y$ we put
$\nu_V(L)=\nu(L|_V)$, where $\nu$ denotes the numerical dimension.

Our main result is the following vanishing theorem.

\begin{theorem}\label{thm:bundle}
Let $E$ be nef and $0\le p,q\le m$. If
\[
          \nu_V(L)>2\dim V-p-q
\]
for every subvariety $V\subseteq Y$ of dimension at least
$\max\{p,q\}$, then
\[
             H^q(X,\Omega_X^p\otimes E)=0 .
\]
\end{theorem}

Note that if $E$ is a line bundle and $p=m$, the only subvariety
we have to consider is $X$. We get in this way the numerical
form of the Kawamata--Viehweg vanishing theorem
\cite{Kaw,Vie,Dem},
\[
       H^q(X,K_X\otimes E)=0\quad\text{for}\quad q>m-\nu_X(E).
\]
If $E$ is ample, then $\nu_V(L)=\dim V$ for every $V$.
Hence the hypothesis reduces to $p+q>N$. This gives Le Potier's
theorem \cite{LP} and, in rank one, the Kodaira--Akizuki--Nakano
vanishing theorem \cite{Kod,AN}.

Already in rank two it is important to consider proper
subvarieties of $Y$. For example, let $E=\OO\oplus\OO(1)$ on
$\PP^2$. In this case $Y$ is the blowing-up of $\PP^3$ at a point
and $L$ is the pullback of $\OO_{\PP^3}(1)$. We have
\[
     \nu_Y(L)=3,\qquad H^2(\PP^2,K_{\PP^2}\otimes E)\simeq\CC .
\]
The exceptional plane is precisely the subvariety for which the
inequality in Theorem~\ref{thm:bundle} fails when $p=q=2$.
We will come back to this example of Ramanujam in
Section~\ref{sec:examples}.

If we want a bound depending only on $p+q$, it is convenient to put
\[
 \delta_{\numer}(E)=\max_{V\subseteq Y}
       \{2\dim V-\nu_V(L)-N\}.
\]
Here and in what follows the maximum is taken over all nonempty
irreducible closed subvarieties, including the ambient variety
when it is irreducible.

\begin{corollary}\label{cor:bundle}
Let $k$ be a nonnegative integer. If $E$ is nef and $\delta_{\numer}(E)\le k$, then
\[
 H^q(X,\Omega_X^p\otimes E)=0\quad\text{for}\quad p+q\ge m+n+k.
\]
In particular, $H^q(X,K_X\otimes E)=0$ for $q\ge n+k$.
\end{corollary}

Suppose that $L$ is semiample, and let $f$ be the morphism given
by a base point free power of $L$. Since $\nu_V(L)=\dim f(V)$,
we see that $\delta_{\numer}(E)$ is the defect of semismallness
of $f$. In this case Corollary~\ref{cor:bundle} follows from
a theorem of Esnault and Viehweg \cite[Theorem~2.4]{EV} and the
isomorphism of Le Potier. If all the fibers of $f$ have dimension
at most $k$, then $\delta_{\numer}(E)\le k$, and we recover
Sommese's theorem for a $k$-ample vector bundle
\cite{Som,Som2} (see also \cite[Chapter~III]{SS}).

Esnault and Viehweg suggest in \cite[Remark~2.5(b)]{EV} that
one should be able to replace the hypotheses on $b$-ampleness
and Iitaka dimension in their theorem by numerical conditions.
For a nef line bundle $M$ on $X$, the two numbers which give such
a condition are
\[
       \max_{V\subseteq X}\{\dim V-\nu_V(M)\}
                \quad\text{and}\quad \nu_X(M).
\]
For $M$ semiample these are the largest dimension of a fiber
and the Iitaka dimension of $M$, respectively. We give the
precise statement in Corollary~\ref{cor:ev}.

By Le Potier's isomorphism, it is enough to prove
Theorem~\ref{thm:bundle} for line bundles on smooth varieties.
It will be important, however, to be able to pass to singular
subvarieties in the course of the proof. We therefore consider
a reduced projective scheme $T$ and a nef line bundle $M$ on $T$.
For every integer $a\ge0$ we put
\begin{equation}\label{eq:B}
 B_a(T,M)=\max_{\substack{V\subseteq T\\ \dim V\ge a}}
                 \{2\dim V-\nu_V(M)\},
\end{equation}
with the convention that $\max\varnothing=-\infty$. We write
$B(T,M)=B_0(T,M)$. We denote by $\DB_T^p$ the $p$-th graded piece
of the Du Bois complex, shifted so that for $T$ smooth we have
$\DB_T^p=\Omega_T^p$.

\begin{theorem}\label{thm:db}
Let $T$ be a reduced projective scheme of pure dimension $d$
over $\CC$, and let $M$ be a nef line bundle on $T$. If $p,q\ge0$
and $a=\max\{p,q\}$, then
\[
 \HH^q(T,\DB_T^p\otimes M)=0\quad\text{for}\quad p+q>B_a(T,M).
\]
\end{theorem}

We give a brief description of the proof. We may assume that
$p,q\le d$, in which case $B_a(T,M)\ge d$. Suppose first that
$p+q=d+1$. The hypothesis implies that $M$ is big on every
irreducible component of $T$. Using a logarithmic vanishing
theorem on a resolution of $T$, we show that restriction induces
an isomorphism
\[
 \HH^q(T,\DB_T^p\otimes M)\simeq
 \HH^q(Z,\DB_Z^p\otimes M|_Z)
\]
for a suitable reduced closed subscheme $Z$ of smaller dimension.
The hypothesis is clearly preserved on $Z$. Notice also that a
scheme of dimension less than either $p$ or $q$ gives zero on
the right. This accounts for the lower bound on $\dim V$
in~\eqref{eq:B}.

Suppose now that $p+q\ge d+2$. If $H$ is a general hyperplane
section of $T$, the conormal sequence, suitably interpreted for
the Du Bois complex, gives
\[
 \HH^q(T,\DB_T^p\otimes M)\simeq
 \HH^{q-1}(H,\DB_H^{p-1}\otimes M|_H).
\]
As both indices decrease by one, we have to estimate
$B_{a-1}(H,M|_H)$. The point is that we can find finitely many
subvarieties of $T$ which suffice to compute all the $B_a(T,M)$
and which also give a bound for the contribution of every
subvariety of $H$. We obtain
\[
 B_{a-1}(H,M|_H)=\max\{d-1,B_a(T,M)-2\}.
\]
Both numbers on the right are strictly smaller than $p+q-2$.
We can therefore apply induction in this case, too.

In Section~\ref{sec:pre} we recall the results we need on numerical
dimension and on the Du Bois complex. We prove the formula for
a hyperplane section in Section~\ref{sec:cut} and the vanishing
theorems in Section~\ref{sec:proof}. In Section~\ref{sec:applications}
we discuss some consequences. In Section~\ref{sec:examples}
we show that the bound on $\dim V$ in Theorem~\ref{thm:db}
is sharp, even for line bundles generated by global sections.

\section{Preliminaries}\label{sec:pre}

All schemes are of finite type over $\CC$. By a variety we mean
an integral scheme, and a subvariety is always closed and endowed
with its reduced structure. We use additive notation for line
bundles when working with divisors. In particular, if $A$ is a
Cartier divisor, $M(A)$ denotes $M\otimes\OO(A)$.

\subsection*{Numerical dimension}
Let $M$ be nef on a projective scheme $T$. For a subvariety
$V\subseteq T$ of dimension $v$ and a very ample divisor $A$, put
\[
 \nu_V(M)=\max\{j\in\{0,\ldots,v\}:
              (M^j A^{v-j}\cdot V)>0\}.
\]
The product uses the first Chern classes of the indicated line
bundles. All mixed intersections of nef classes are nonnegative.
For any two ample classes $A,A'$ one can choose $b$ so that
$bA-A'$ and $bA'-A$ are ample. Comparing the corresponding
intersections shows that $\nu_V(M)$ is independent of $A$.
Similarly, using $bA-M$ ample gives
\[
 M^{j+1}A^{v-j-1}\cdot V\le b\,M^j A^{v-j}\cdot V
                  \qquad (0\le j<v).
\]
Thus every exponent from $0$ to $\nu_V(M)$ gives a positive
intersection.

We will use two standard facts about bigness (see \cite[Chapters
1 and 2]{Laz}). On an integral projective variety $V$, a nef line
bundle is big if and only if its top self-intersection is positive.
By Kodaira's lemma a big line bundle $P$ admits a decomposition
$bP\sim A_V+F$, where $b$ is a positive integer, $A_V$ is ample
and $F$ is effective Cartier. One can prescribe $A_V$ in advance.
In particular, $P$ restricts to a big line bundle on each
subvariety not contained in $\Supp F$.

\begin{lemma}\label{lem:mon}
Let $R\subseteq V\subseteq T$ be subvarieties, with $\dim V=v$.
We have $\nu_R(M)\le\nu_V(M)$. Moreover, if $V\cap H$ is an
integral hyperplane section of $V$, then
\[
 \nu_{V\cap H}(M)=\min\{\nu_V(M),v-1\}.
\]
\end{lemma}
\begin{proof}
Put $c=\codim_V R$. We may assume that $c>0$. Choose $b$ such
that $\mathcal I_{R/V}(bA)$ is generated by global sections.
We intersect $[V]$ successively with $c$ general divisors in
$|bA|$ containing $R$. At each step the components of the cycle
to be intersected have dimension greater than $\dim R$. Since the
base locus is $R$, all the intersections are proper. The resulting
cycle is of the form $e[R]+Z$, with $e>0$ and $Z$ effective.
If $j=\nu_R(M)$, nefness gives
\[
 b^c(M^j A^{v-j}\cdot V)
 \ \ge\ M^j A^{\dim R-j}\cdot R>0 .
\]
This proves the first assertion. For the second, take $A$ to be
the hyperplane class. The defining intersection for the section
equals $M^j A^{v-j}\cdot V$ for $0\le j\le v-1$.
\end{proof}

For $0\le a\le d=\dim T$ one has $d\le B_a(T,M)\le 2d$,
by considering a component of dimension $d$. For any reduced
closed subscheme $Z$ we have
\begin{equation}\label{eq:closed}
 B_a(Z,M|_Z)\le B_a(T,M).
\end{equation}
This follows from the indexing sets in \eqref{eq:B}. If $M$ is
ample then $B_a(T,M)=d$ for $0\le a\le d$.

\subsection*{The Du Bois complex}
We recall two properties of the Du Bois complex. For a reduced
scheme $T$ let $(\DB_T^\bullet,F)$ be the filtered de Rham
complex of Du Bois \cite{DB}. We use the convention
\[
 \DB_T^p=\Gr_F^p\DB_T^\bullet[p]\in D^b_{\mathrm{coh}}(T).
\]
For a proper hyperresolution $\epsilon:T_\bullet\to T$ by smooth schemes,
one has $\DB_T^p\simeq\RR\epsilon_*\Omega_{T_\bullet}^p$.
In particular, these complexes are concentrated in nonnegative
cohomological degrees, and on smooth $T$ one has
$\DB_T^p\simeq\Omega_T^p$ in degree zero. We set $\DB_T^p=0$
for $p<0$. We use $\HH$ for hypercohomology. When a complex on
a closed subscheme is viewed on the ambient scheme, pushforward
by the closed immersion is understood.

\begin{proposition}[Steenbrink]\label{prop:steen}
Let $Z\subset T$ be a reduced closed subscheme. Suppose that
$\mu:\widetilde T\to T$ is a proper resolution, isomorphic over
$T\setminus Z$, and that $D=(\mu^{-1}Z)_{\red}$ is a simple
normal crossings divisor. There is a distinguished triangle
\begin{equation}\label{eq:steen}
 \RR\mu_*\Omega_{\widetilde T}^p(\log D)(-D)
       \longrightarrow\DB_T^p\longrightarrow\DB_Z^p
       \xrightarrow{+1}.
\end{equation}
\end{proposition}

See \cite[Example~(3.2) and Proposition~(3.3)]{St} and
\cite[Proposition~2.2(2)]{SVV}. Recall that for a simple normal
crossings divisor $D$, the complex $\DB_D^p$ is represented by
$\Omega_D^p$ modulo torsion. The kernel of the map from
$\Omega_{\widetilde T}^p$ to this quotient is
$\Omega_{\widetilde T}^p(\log D)(-D)$. This explains the twist
in~\eqref{eq:steen}.

\begin{proposition}[Shen--Venkatesh--Vo]\label{prop:conormal}
If $i:H\hookrightarrow T$ is a general hyperplane section of a
reduced projective scheme, there is a distinguished triangle
\begin{equation}\label{eq:conormal}
 \DB_H^{p-1}(-H)\longrightarrow\LL i^*\DB_T^p
       \longrightarrow\DB_H^p\xrightarrow{+1}.
\end{equation}
\end{proposition}

This is \cite[Lemma~3.2]{SVV}. In fact, for $T$ smooth one has
the usual exact sequence
\[
 0\longrightarrow\Omega_H^{p-1}(-H)
 \longrightarrow\Omega_T^p|_H\longrightarrow\Omega_H^p
 \longrightarrow0.
\]
For an arbitrary reduced $T$ one applies this sequence on a
hyperresolution and uses base change for a general $H$. Note
that the restriction in the middle of~\eqref{eq:conormal} is
the derived restriction.

\subsection*{Resolutions and logarithmic vanishing}
We will use the following form of logarithmic Akizuki--Nakano
vanishing. A rational divisor is ample if some positive integral
multiple is an ample Cartier divisor.

\begin{theorem}[Arapura--Matsuki--Patel--W{\l}odarczyk]\label{thm:log}
Let $U$ be a smooth projective $d$-fold, let $D$ be a reduced
simple normal crossings divisor on $U$, and let $P$ be a line
bundle. Suppose there is an effective rational divisor $\Delta$
supported on $D$, with all coefficients less than one, such that
$P-\Delta$ is ample. Then
\begin{equation}\label{eq:log}
 H^q(U,\Omega_U^p(\log D)(-D)\otimes P)=0
                       \qquad(p+q>d).
\end{equation}
\end{theorem}

This is \cite[Corollary~4.0.2]{AMPW}, with the numbering of the
preprint. To see it also from Theorem~2.1.1 of loc.\ cit., choose
an integral divisor representing $P$ and take $A=P-\Delta$,
$F=\lceil A\rceil-A$ and $G=D$. We have $F=\Delta$ and
$\lceil A\rceil-G=P-D$.

We make the following observation concerning resolutions.
If $W$ is
integral and projective and $G$ is an effective Cartier divisor
containing $\Sing W$ in its support, we choose a projective log
resolution $\mu:U\to W$ of $(W,\Supp G)$, isomorphic off
$\Supp G$. We may assume that there is an effective divisor $J$
supported on $(\mu^{-1}\Supp G)_{\red}$ such that $-J$ is
$\mu$-ample.
Indeed one can use embedded resolution by blowups with centers
over $\Supp G$ and then resolve the boundary \cite{Hir}.
The negative of the exceptional divisor of a blowup is relatively
ample. If $\rho$ is the next blowup and $F$ its exceptional
divisor, replace the preceding $J$ by
$F+b\rho^*J$ for $b$ sufficiently large. This uses the
composition property of relative ampleness. Restricting to the
strict transform preserves relative ampleness. If $\mu$ is an
isomorphism one may take $J=0$.

For a reduced pure-dimensional projective scheme $T$ of positive
dimension, such resolutions can be chosen separately on its
components $T_i$. Choose the supports of the $G_i$ to contain
\begin{equation}\label{eq:bad}
 \Sing T_i\ \cup\ \bigcup_{j\ne i}(T_i\cap T_j).
\end{equation}
Such divisors exist by global generation of the ideal of a proper
closed subset after a sufficiently ample twist. Then
$Z=(\bigcup_i\Supp G_i)_{\red}$ meets $T_i$ in precisely $\Supp G_i$
set-theoretically. It is empty or pure of dimension $\dim T-1$.
The disjoint union of the resolutions satisfies the hypotheses of
Proposition~\ref{prop:steen}.

\begin{lemma}\label{lem:range}
If $T$ is reduced, projective and pure of dimension $d$ and $P$
is any line bundle, then
\[
 \HH^q(T,\DB_T^p\otimes P)=0
             \quad\text{if }p>d\ \text{or }\ q>d .
\]
\end{lemma}
\begin{proof}
Induct on $d$, starting with a finite reduced scheme. Use the
preceding choice of $Z$ and $\mu$, and tensor \eqref{eq:steen}
by $P$. By the projection formula the first term gives the group
$H^q(\widetilde T,\Omega_{\widetilde T}^p(\log D)(-D)\otimes\mu^*P)$.
It vanishes for $p>d$ by rank and for $q>d$ by dimension.
The group on $Z$ vanishes by induction. Exactness gives the result.
\end{proof}

\subsection*{The projective bundle}
We recall the following result of Le Potier.

\begin{proposition}[Le Potier]\label{prop:lp}
If $E$ is a vector bundle on the smooth variety $X$ and
$\pi:Y=\PP_X(E)\to X$, $L=\OO_Y(1)$, then for all $p,q\ge0$
\[
 H^q(X,\Omega_X^p\otimes E)
      \simeq H^q(Y,\Omega_Y^p\otimes L).
\]
\end{proposition}
\begin{proof}
See \cite{LP} and \cite[p.~74, Corollaires~1 and~2]{Ve},
where the dual convention for projective bundles is used.
The cotangent sequence of $\pi$ gives a filtration of
$\Omega_Y^p\otimes L$
with graded pieces
\[
 \pi^*\Omega_X^{p-j}\otimes\Omega_{Y/X}^j\otimes L,
                   \qquad 0\le j\le\min(p,n-1).
\]
For $1\le j\le n-1$, Bott's formula on the fibers gives
\[
 H^i(\PP^{n-1},\Omega_{\PP^{n-1}}^j(1))=0 \qquad(i\ge0).
\]
By cohomology and base change all direct images of the terms
with $j>0$ vanish.
For $j=0$ the projection formula, $\pi_*L=E$ and
$R^i\pi_*L=0$ for $i>0$ give
$\RR\pi_*(\Omega_Y^p\otimes L)\simeq\Omega_X^p\otimes E$.
Taking cohomology proves the assertion.
\end{proof}

\section{Numerical Dimension on a Hyperplane Section}\label{sec:cut}

Our purpose in this section is to compare $B_{a-1}(H,M|_H)$
and $B_a(T,M)$ for a general hyperplane section $H$ of $T$.
For related results in the semiample case we refer to
\cite[Proposition~4.7.5]{dCM}, \cite[Proposition~3.3]{HSX}
and \cite[Proposition~3.8]{Hu}.

Lemma~\ref{lem:mon} deals with a fixed $W$ intersected with $H$.
To treat arbitrary subvarieties of $H$ we need a bound which
holds on one open set for all $V$ meeting it.

\begin{lemma}\label{lem:open}
Let $W$ be an integral projective variety of dimension $w$ and
let $M$ be nef on $W$. There is a nonempty open set $W^\circ$
such that for every subvariety $V$ meeting $W^\circ$ one has
\begin{equation}\label{eq:open}
 \nu_V(M)\ge \nu_W(M)-\codim_W V .
\end{equation}
\end{lemma}

\begin{proof}
Put $r=\nu_W(M)$. If $r=0$ the assertion is clear. If $r=w$, take
for $W^\circ$ the complement of the support of the effective
divisor in Kodaira's lemma. We may therefore assume $0<r<w$.
Fix a very ample divisor $A$ on $W$.

We consider the family of intersections of $w-r$ general
members of $|A|$. By Bertini's theorem and generic flatness
there is a dense open subset $S$ of $|A|^{w-r}$ over which
the family is flat with geometrically integral fibers of
dimension $r$. We denote by
\[
       W \ \xleftarrow{\ e\ }\ \mathcal U
              \ \xrightarrow{\ f\ }\ S
\]
the two projections from the incidence variety. Before
restriction to $S$, this variety is a fiber product of projective
bundles over $W$. It follows that $\mathcal U$ is integral and
$e$ is dominant, even after shrinking $S$.

Let $\eta$ be the generic point of $S$. The restriction of
$e^*M$ to the geometric generic fiber is nef, as we see by
approximating $M$ by the ample rational classes $M+\epsilon A$.
It is also big, since
\[
       \bigl(e^*M|_{\mathcal U_{\bar\eta}}\bigr)^r
                        =M^r A^{w-r}\cdot W>0 .
\]
By Kodaira's lemma there is an integer $b>0$ such that
$\mathcal L=e^*\OO_W(bM-A)$ has a nonzero section on this
fiber. Since taking global sections commutes with extension of
the ground field,
\[
 (f_*\mathcal L)_\eta
      =H^0(\mathcal U_\eta,\mathcal L|_{\mathcal U_\eta})\ne0.
\]
After replacing $S$ by a smaller open set we thus get a nonzero
section $\sigma$ of $\mathcal L$.

By Chevalley's theorem $e(\{\sigma\ne0\})$ is a dense
constructible subset of $W$, hence contains a nonempty open
set $W^\circ$. Suppose that $V$ meets $W^\circ$ and choose a
closed point $x$ in the intersection. There is a closed point
$s\in S$ such that $x\in U_s=f^{-1}(s)$ and
$\sigma|_{U_s}(x)\ne0$, where we identify $U_s$ with its image
in $W$. Let $R$ be an irreducible component of $V\cap U_s$
through $x$. As $U_s$ is cut out by $w-r$ equations,
\[
                \dim R\ge\dim V-(w-r).
\]
Since $(bM-A)|_R$ has a nonzero section, $M|_R$ is big.
Lemma~\ref{lem:mon} therefore gives
\[
       \nu_V(M)\ge\nu_R(M)=\dim R\ge r-\codim_W V,
\]
as required.
\end{proof}

\begin{corollary}\label{cor:finite}
For a reduced projective scheme $T$ and a nef line bundle $M$
there is a finite collection $\mathcal W$ of subvarieties of $T$
such that each subvariety $V$ of $T$ is contained in some
$W\in\mathcal W$ with
\begin{equation}\label{eq:finite}
 2\dim V-\nu_V(M)
 \le 2\dim W-\nu_W(M)-\codim_W V .
\end{equation}
In particular all the maxima $B_a(T,M)$ can be computed using
only members of $\mathcal W$.
\end{corollary}
\begin{proof}
Start with the components of $T$. For each component $W$ take
the open set of Lemma~\ref{lem:open} and repeat on all components
of its complement. The process is finite since dimensions decrease.
Given $V$, proceed until $V\subseteq W$ meets $W^\circ$. Then
\eqref{eq:finite} is \eqref{eq:open} rearranged. If $\dim V\ge a$,
the same is true of $W$.
\end{proof}

\begin{proposition}\label{prop:cut}
Let $T$ be a reduced pure-dimensional projective scheme of
dimension $d\ge1$, and let $M$ be nef on $T$. If $H$ is a
general hyperplane section in a fixed embedding, then for
every $1\le a\le d$ we have
\begin{equation}\label{eq:cut}
 B_{a-1}(H,M|_H)=\max\{d-1,B_a(T,M)-2\}.
\end{equation}
\end{proposition}
\begin{proof}
Choose $\mathcal W$ as in Corollary~\ref{cor:finite}. We can
take $H$ reduced and pure of dimension $d-1$, avoiding the
zero-dimensional members, meeting the positive-dimensional
members properly and cutting each member of dimension at least
two integrally. Only finitely many Bertini conditions are involved.

For the lower bound, take $W\in\mathcal W$ attaining $B_a(T,M)$.
Since $\dim W\ge a\ge1$, any component $V$ of $W\cap H$ has
dimension $\dim W-1\ge a-1$. Lemma~\ref{lem:mon} implies
\[
 2\dim V-\nu_V(M)\ge 2\dim W-2-\nu_W(M)=B_a(T,M)-2 .
\]
Also $B_{a-1}(H,M|_H)\ge d-1$.

For the upper bound fix $V\subseteq H$ with $\dim V\ge a-1$.
Choose $W$ as in \eqref{eq:finite}, put $w=\dim W$ and set
$c=\codim_W V$. The choice of $H$ implies $c\ge1$ and
$w\ge a$. If $c\ge2$, \eqref{eq:finite} immediately gives the
bound $B_a(T,M)-2$.

Suppose $c=1$. A point contributes zero, so we may assume
$w\ge2$. Then $V=W\cap H$ by irreducibility. If $\nu_W(M)=w$,
the contribution of $V$ is $w-1\le d-1$. Otherwise
Lemma~\ref{lem:mon} gives $\nu_V(M)=\nu_W(M)$, and hence
\[
       2\dim V-\nu_V(M)=2w-\nu_W(M)-2\le B_a(T,M)-2 .
\]
This proves the equality.
\end{proof}

\begin{remark}\label{rem:defect}
Put $\delta(T,M)=B(T,M)-d$. For $d\ge1$ a point cannot
attain the maximum defining $B(T,M)$. Hence $B_1(T,M)=B(T,M)$
and~\eqref{eq:cut} gives
\[
 \delta(H,M|_H)=\max\{0,\delta(T,M)-1\}.
\]
\end{remark}

\section{Proof of the Vanishing Theorems}\label{sec:proof}

In order to prove Theorem~\ref{thm:db} we will use two
isomorphisms. The first one allows us to replace $T$ by a
closed subscheme without changing $p$ and $q$. The second one,
valid one degree higher, will be used together with the formula
in Proposition~\ref{prop:cut}.

\begin{proposition}\label{prop:localize}
Let $T$ be reduced, projective and pure of dimension $d>0$.
Suppose that $M$ is nef on $T$ and big on every irreducible
component. There is a reduced closed subscheme $Z$ containing
$\Sing T$, empty or pure of dimension $d-1$, such that restriction
induces an isomorphism
\begin{equation}\label{eq:restrictZ}
 \HH^q(T,\DB_T^p\otimes M)
           \ \xrightarrow{\ \sim\ }\
 \HH^q(Z,\DB_Z^p\otimes M|_Z)
\end{equation}
whenever $p+q>d$.
\end{proposition}

\begin{proof}
For every irreducible component $T_i$ put $M_i=M|_{T_i}$.
We can write $a_iM_i\sim A_i+G_i$, where $a_i$ is a positive
integer, $A_i$ is ample and $G_i$ is an effective Cartier divisor
whose support contains the set in~\eqref{eq:bad}.

Indeed, by Kodaira's lemma we can write $b_iM_i\sim A_i+F_i$
with $A_i$ ample and $F_i$ effective. For $k$ large enough
there is a divisor $F_i'\in |(k-1)A_i|$ containing the given
closed set. We may take $a_i=kb_i$ and $G_i=kF_i+F_i'$.

Let $Z$ be the reduced union of the supports of the $G_i$
and $\mu:\widetilde T\to T$ the disjoint union of the log resolutions
$\mu_i:U_i\to T_i$ chosen as in Section~\ref{sec:pre}. Put
\[
 P_i=\mu_i^*M_i,\qquad
 D_i=(\mu_i^{-1}\Supp G_i)_{\red},\qquad
 D=(\mu^{-1}Z)_{\red}.
\]
In particular $D|_{U_i}=D_i$. Choose $J_i\ge0$ supported on
$D_i$ with $-J_i$ relatively ample over $T_i$. For a sufficiently
small positive rational $\epsilon_i$ put
\[
 C_i=\frac{1}{a_i}\mu_i^*G_i+\epsilon_iJ_i.
\]
Since $-J_i$ is $\mu_i$-ample and $A_i$ is ample,
\[
       P_i-C_i\sim_{\QQ}\frac{1}{a_i}\mu_i^*A_i-\epsilon_iJ_i
\]
is ample. Note that $C_i$ is effective and supported on $D_i$,
but its coefficients need not be less than one. This is where
we use the nefness of $M_i$. For every rational $0<t<1$,
\[
        P_i-tC_i=(1-t)P_i+t(P_i-C_i)
\]
is ample. Taking $t$ sufficiently small, we may therefore apply
Theorem~\ref{thm:log} with $\Delta_i=tC_i$. We obtain
\begin{equation}\label{eq:upstairs}
 H^j(\widetilde T,\Omega_{\widetilde T}^p(\log D)(-D)
                     \otimes\mu^*M)=0\qquad(p+j>d).
\end{equation}
For a related vanishing theorem in which the boundary is obtained
by resolving the singularities of a Hermitian metric, see
Watanabe \cite[Theorem~1.5]{Wat}.

We now tensor~\eqref{eq:steen} by $M$ and take hypercohomology.
By the projection formula, the two groups on either side of
the restriction map in~\eqref{eq:restrictZ} are those
in~\eqref{eq:upstairs} for $j=q$ and $j=q+1$. Both are zero.
\end{proof}

As a first consequence we recover the vanishing theorem of
Steenbrink \cite{St} for an ample line bundle $A$ on a reduced
projective scheme $T$ of pure dimension $d$,
\begin{equation}\label{eq:ample}
 \HH^q(T,\DB_T^p\otimes A)=0\qquad\text{if}\quad p+q>d.
\end{equation}
Indeed, this follows by induction on $d$ from
Proposition~\ref{prop:localize}, since $A|_Z$ is ample when $Z$
is nonempty. The case $d=0$ is clear.

\begin{proposition}\label{prop:shift}
Let $T$ be a reduced projective scheme of pure dimension $d$,
$M$ a nef line bundle on $T$, and $H$ a general hyperplane
section. If $0\le p,q\le d$ and $p+q\ge d+2$, we have an
isomorphism
\begin{equation}\label{eq:shift}
 \HH^{q-1}(H,\DB_H^{p-1}\otimes M|_H)
        \ \xrightarrow{\ \sim\ }\
 \HH^q(T,\DB_T^p\otimes M).
\end{equation}
\end{proposition}
\begin{proof}
Let $i:H\hookrightarrow T$ be the inclusion. Put
$A=M(H)$, $M_H=M|_H$ and
$Q=(\LL i^*\DB_T^p)\otimes A|_H$.
Tensoring the exact sequence
\[
 0\longrightarrow\OO_T\longrightarrow\OO_T(H)
           \longrightarrow i_*\OO_H(H)\longrightarrow0
\]
in the derived category with $\DB_T^p\otimes M$, we get the triangle
\[
 \DB_T^p\otimes M\longrightarrow\DB_T^p\otimes A
              \longrightarrow i_*Q\xrightarrow{+1}.
\]
Since $A$ is ample and $p+q-1>d$, the middle term has zero
hypercohomology in degrees $q-1$ and $q$ by~\eqref{eq:ample}.
Hence we have an isomorphism
\[
        \HH^{q-1}(H,Q)\xrightarrow{\ \sim\ }
                 \HH^q(T,\DB_T^p\otimes M).
\]

On the other hand, tensoring~\eqref{eq:conormal} by $A|_H$ gives
\[
 \DB_H^{p-1}\otimes M_H\longrightarrow Q\longrightarrow
                \DB_H^p\otimes A|_H\xrightarrow{+1}.
\]
Since $p+q-2>d-1$, the last term has zero hypercohomology
in degrees $q-2$ and $q-1$ by~\eqref{eq:ample} on $H$. The
first map thus induces an isomorphism in degree $q-1$.
Composing it with the connecting homomorphism above
gives~\eqref{eq:shift}.
\end{proof}

\begin{proof}[Proof of Theorem~\ref{thm:db}]
We argue by induction on $d$, the case $d=0$ being clear.
By Lemma~\ref{lem:range} we may assume $0\le p,q\le d$.
If $a=\max\{p,q\}$, then $p+q>B_a(T,M)\ge d$.

If $p+q=d+1$, then $B_a(T,M)=d$. For every component $T_i$
we thus have $2d-\nu_{T_i}(M)\le d$, so $M|_{T_i}$ is big.
By Proposition~\ref{prop:localize} it suffices to show that
$\HH^q(Z,\DB_Z^p\otimes M|_Z)=0$. This is clear if $Z$ is
empty and follows from Lemma~\ref{lem:range} if $a>\dim Z$.
Otherwise we apply induction, since
\[
             B_a(Z,M|_Z)\le B_a(T,M)<p+q .
\]

Suppose now that $p+q\ge d+2$. In particular $p,q\ge2$.
Let $H$ be a general hyperplane section of $T$. Since
$\max\{p-1,q-1\}=a-1$, Proposition~\ref{prop:cut} gives
\[
 B_{a-1}(H,M|_H)
   =\max\{d-1,B_a(T,M)-2\}<(p-1)+(q-1).
\]
We conclude by induction using Proposition~\ref{prop:shift}.
\end{proof}

\begin{proof}[Proof of Theorem~\ref{thm:bundle} and Corollary~\ref{cor:bundle}]
Put $a=\max\{p,q\}$. Since $p+q>B_a(Y,L)$, it follows from
Proposition~\ref{prop:lp} and Theorem~\ref{thm:db} that
\[
 H^q(X,\Omega_X^p\otimes E)
      \simeq H^q(Y,\Omega_Y^p\otimes L)=0 .
\]
For the corollary, use $B_a(Y,L)\le B(Y,L)=N+\delta_{\numer}(E)$
and $N=m+n-1$.
\end{proof}

\section{Consequences of the Numerical Criterion}\label{sec:applications}

\subsection*{The question of Esnault and Viehweg}
Let $T$ be a smooth projective variety of dimension $d$ and
let $M$ be a nef line bundle on $T$. In order to compare
Theorem~\ref{thm:db} with the result of Esnault and Viehweg
it is convenient to use Serre duality. We have
\[
 H^j(T,\Omega_T^i\otimes M^{-1})^\vee
       \simeq H^{d-j}(T,\Omega_T^{d-i}\otimes M).
\]
Since $\max\{d-i,d-j\}=d-\min\{i,j\}$, we obtain
\begin{equation}\label{eq:dual}
 H^j(T,\Omega_T^i\otimes M^{-1})=0
 \quad\text{if}\quad i+j<2d-B_{d-\min\{i,j\}}(T,M)
\end{equation}
for $0\le i,j\le d$. In particular, the group vanishes if
$i+j<d-\delta(T,M)$, where $\delta(T,M)=B(T,M)-d$ as in
Remark~\ref{rem:defect}. We will also use the integer
\[
             b(T,M)=\max_{V\subseteq T}\{\dim V-\nu_V(M)\}.
\]
If $f:T\to\PP^r$ is given by a base point free power of $M$,
then $\nu_V(M)=\dim f(V)$ and $\nu_T(M)=\kappa(M)$, the Iitaka
dimension of $M$.
Moreover, $b(T,M)$ is the maximum fiber dimension of $f$.
Indeed, $\dim V-\dim f(V)$ is the dimension of a general
fiber of $V\to f(V)$. Conversely, each irreducible component
of a fiber occurs among the $V$ in the definition of $b(T,M)$.
Similarly,
\[
 \delta(T,M)=\max_{V\subseteq T}\{2\dim V-\dim f(V)-d\}
\]
is the defect of semismallness \cite[Definition~4.10]{EV2}.
Thus the bound $i+j<d-\delta(T,M)$ is precisely the one
in \cite[Theorem~2.4]{EV}.

In particular, if $M$ is $b$-ample, Esnault and Viehweg obtain
the vanishing of $H^j(T,\Omega_T^i\otimes M^{-1})$ for
$i+j<\min\{\kappa(M),d-b+1\}$ (see also
\cite[Corollary~6.6]{EV2}). The following gives the numerical
version asked for in \cite[Remark~2.5(b)]{EV} when $M$ is nef
and $T$ is smooth and projective.

\begin{corollary}\label{cor:ev}
For a nef $M$ on $T$ one has
\[
 H^j(T,\Omega_T^i\otimes M^{-1})=0
 \quad\text{if}\quad
 i+j<\min\{\nu_T(M),d-b(T,M)+1\}.
\]
\end{corollary}
\begin{proof}
If $V\subsetneq T$, then
\[
  2\dim V-\nu_V(M)\le\dim V+b(T,M)\le d-1+b(T,M).
\]
Taking into account also the term corresponding to $T$, we get
\begin{equation}\label{eq:defect}
 d-\nu_T(M)\le\delta(T,M)
 \le\max\{d-\nu_T(M),b(T,M)-1\}\le b(T,M).
\end{equation}
It follows that
\[
 i+j<\min\{\nu_T(M),d-b(T,M)+1\}
       \le d-\delta(T,M)=2d-B(T,M).
\]
Our assertion now follows from~\eqref{eq:dual}, since
$B_{d-\min\{i,j\}}(T,M)\le B(T,M)$.
\end{proof}

For $T=\PP_X(E)$ and $M=\OO_T(1)$, Sommese's $k$-ampleness
means that $M$ is semiample and $b(T,M)\le k$. In view
of~\eqref{eq:defect}, Corollary~\ref{cor:bundle} gives
\cite[Proposition~II]{Som} in the case of a single vector
bundle. More generally, if $M$ is nef, the two inequalities
\[
             b(T,M)\le k+1,\qquad \nu_T(M)\ge N-k
\]
suffice for Corollary~\ref{cor:bundle}, with $N=\dim T$.
For the semiample case compare \cite[Corollary~2.4]{dC}.
For a different numerical condition using families of subvarieties
see Shiffman \cite[Theorem~2]{Sh}.

Debarre \cite{Deb} observes that Sommese's vanishing range still
holds after tensoring a $k$-ample bundle $E$ by a nef line
bundle $P$. This also follows from Corollary~\ref{cor:bundle}.
Indeed, under the canonical identification of the projective
bundles, the tautological line bundle becomes $L\otimes\pi^*P$.
The nonnegativity of mixed intersections of nef classes gives
$\nu_V(L\otimes\pi^*P)\ge\nu_V(L)$ for every $V$.

\subsection*{The codimension bound}
We return for a moment to the case when $M$ is semiample.
Let $f:T\to\PP^r$ be as above and let $0\le p,q\le d$.
Put $a=\max\{p,q\}$ and $\ell=d-a$. A subvariety occurs in
the definition of $B_a(T,M)$ if and only if its codimension
in $T$ is at most $\ell$.
In the notation of Li and Zheng
\cite[Proposition~3.22]{LZ}, we have
\[
 B_a(T,M)-d
 =\max_{\codim_T V\le\ell}\{2\dim V-\dim f(V)-d\}
 =r_\ell(f).
\]
For $p+q>d$ put $D=2d-p-q+1$. The inequality
$p+q>B_a(T,M)$ is equivalent to $r_\ell(f)\le d-D$, i.e., to
\[
 \nu_V(M)\ge D-2c
       \qquad\text{for all } V\text{ of codimension }c\le\ell .
\]
Since $2\ell+1\le D\le d$, this is precisely the condition
called $D$-lef below degree $\ell+1$ by Hu
\cite[Theorem~1.2]{Hu}. In both works the condition governs
cup product on ordinary cohomology. Theorem~\ref{thm:db} uses
the same inequality to give vanishing for $\Omega_T^p\otimes M$
in degree $q$, even when no positive power of $M$ is generated
by global sections.

\subsection*{The augmented base locus}
For a big and nef $M$ on $T$ write $e=\dim\Bplus(M)$, with
$e=-1$ for the empty set. Recall that $\Bplus(M)$ is the
intersection of the supports of all effective rational divisors
$F$ in decompositions $M\sim_{\QQ} A+F$ with $A$ ample.
If $V\not\subseteq\Bplus(M)$, one such decomposition restricts
to $V$, so $\nu_V(M)=\dim V$. In particular
\[
              B(T,M)\le\max\{d,2e\}.
\]
Since $\max\{d,2e\}\le d+\max\{e,0\}$, we recover in particular
the bound of Wu \cite[Theorem~1]{Wu}. If we keep track of both
$p$ and $q$, we get the following.

\begin{corollary}\label{cor:aug}
If $M$ is big and nef, then
$H^q(T,\Omega_T^p\otimes M)=0$ provided that
\[
                p+q>d\quad\text{and}\quad \max\{p,q\}>e .
\]
\end{corollary}
\begin{proof}
Every subvariety tested in Theorem~\ref{thm:db} has dimension
greater than $e$. Its contribution is its dimension, at most $d$.
\end{proof}

\subsection*{The top row and the determinant}
For $p=d$ the criterion gives $q>d-\nu_T(M)$. For a
Kawamata--Viehweg--Nadel theorem on compact K\"ahler manifolds
using the numerical dimension of a singular Hermitian line
bundle and a multiplier ideal, see Cao \cite{Cao}.

Taking $q=d$ and applying Serre duality gives
$H^0(T,\Omega_T^i\otimes M^{-1})=0$ if $i<\nu_T(M)$.
This is the nef case of Bogomolov vanishing studied by
Mourougane \cite{Mou}. For a logarithmic version with a
pseudoeffective line bundle, see Li, Meng, Pang, Qing and Zhou
\cite[Theorem~1.3]{LMPQZ}.

The case $p=d$ gives the following result for symmetric powers
of a vector bundle. Note that in this case it is enough to know
the numerical dimension of the tautological line bundle on the
whole projective bundle. For related vanishing theorems see
Schneider \cite{Sch} and Manivel \cite{Man}.

\begin{corollary}\label{cor:det}
With the notation of Theorem~\ref{thm:bundle}, for every integer
$j\ge0$ one has
\[
 H^q(X,K_X\otimes\Sym^j E\otimes\det E)=0
               \qquad(q>N-\nu_Y(L)).
\]
\end{corollary}
\begin{proof}
By the relative Euler sequence,
$K_Y=\pi^*(K_X\otimes\det E)\otimes L^{-n}$. Since $j\ge0$,
$\pi_*L^j=\Sym^j E$ and $R^i\pi_*L^j=0$ for $i>0$. Hence
\[
 H^q(X,K_X\otimes\Sym^j E\otimes\det E)
       \simeq H^q(Y,K_Y\otimes L^{n+j}).
\]
It suffices to apply the case $p=N$ of Theorem~\ref{thm:db}
on $Y$, observing that $\nu_Y(L^{n+j})=\nu_Y(L)$.
\end{proof}

For comparison, Proposition~\ref{prop:lp} gives
\[
 H^q(X,K_X\otimes E)\simeq H^q(Y,\Omega_Y^m\otimes L).
\]
If $n>1$, then $m<N$. In applying Theorem~\ref{thm:db} we
must therefore consider also the proper subvarieties of $Y$
of dimension at least $m$ when $q\le m$.

\section{Examples and Sharpness}\label{sec:examples}

\begin{example}[The exceptional plane]\label{ex:plane}
Take $X=\PP^2$ and $E=\OO\oplus\OO(1)$ as in the
introduction. This is the projective bundle description of
Ramanujam's example \cite{Ram}, see also
\cite[Examples~4.1 and~4.2]{LN}. The map of $Y$ given by $L$
is the blowdown $\operatorname{Bl}_x\PP^3\to\PP^3$.
The section $S$ from the trivial quotient is the exceptional
plane, and $L|_S$ is trivial. Hence
\[
 \nu_Y(L)=3,\qquad B(Y,L)=B_2(Y,L)=4,\qquad B_3(Y,L)=3 .
\]
The hypothesis of Theorem~\ref{thm:db} fails for $(p,q)=(2,2)$.
In fact, by Proposition~\ref{prop:lp} we have
\[
 H^2(Y,\Omega_Y^2\otimes L)
   \simeq H^2(\PP^2,\OO(-3)\oplus\OO(-2))\simeq\CC .
\]
In bidegree $(3,1)$ the sum of the indices is still four, but
the plane is now excluded from the test. In this case
$H^1(Y,K_Y\otimes L)=0$.
\end{example}

One might ask whether in Theorem~\ref{thm:db} it suffices to
consider subvarieties of only some of the dimensions between
$\max\{p,q\}$ and $d$. The next proposition shows that, in
general, we cannot omit any of these dimensions. In fact, in
the example below $T$ is itself a projective bundle over a
smooth $h$-fold and $M$ is its tautological line bundle.

\begin{proposition}\label{prop:optimal}
Let $0\le p,q\le d$ with $p+q>d$, and let
$\max\{p,q\}\le h\le d$. There exist a smooth projective $d$-fold
$T$, a globally generated line bundle $M$ and an $h$-dimensional
subvariety $V$ such that
\[
 \begin{gathered}
  2\dim V-\nu_V(M)=p+q,\\
  2\dim W-\nu_W(M)<p+q \quad\text{for every }W\ne V,
 \end{gathered}
\]
and $H^q(T,\Omega_T^p\otimes M)\ne0$.
\end{proposition}
\begin{proof}
Set $u=p+q-h$, $r=2h-p-q$, $s=d-h$.
Thus $u\ge1$, $r,s\ge0$, $r+u=h$ and $r+u+s=d$.
Let $C$ be a smooth curve of genus at least two, put $Z=C^r$,
and take $Z$ to be a point if $r=0$. Consider
\[
 \rho:F=\PP_{\PP^u}\bigl(\OO\oplus\OO(1)^{\oplus s}\bigr)
                \longrightarrow\PP^u,\qquad \xi=\OO_F(1).
\]
Write $S$ for the section associated to the trivial quotient.
When $s=0$ we have $F=S=\PP^u$ and $\xi=\OO_F$.
Put $T=Z\times F$, $M=K_Z\boxtimes\xi$, $V=Z\times S$.
The canonical line bundle of $C$ is ample and generated by
global sections. Thus $M$ is globally generated. Its restriction
to $V$ comes from $K_Z$, so $\nu_V(M)=r$ and $2h-r=p+q$.

The map defined by $\xi$ contracts $S$ to a point and is
one-to-one off $S$. To see this for $s>0$, choose a local lift
$x=(x_0,\ldots,x_u)$ of a point of $\PP^u$. In the corresponding
quotient coordinates on the fiber the map is
\[
       [a:b_1:\cdots:b_s]\longmapsto [a:b_1x:\cdots:b_sx].
\]
A nonzero block determines $[x]$, and on a fixed fiber the map is
a linear embedding. The morphism given by $K_Z$ is finite onto
its image. Since the map defined by $M$ is the product of these
maps followed by a Segre embedding, $\nu_W(M)=\dim W$ whenever
$W\not\subseteq V$. Such a $W$ contributes at most $d<p+q$.
If $W\subsetneq V$, then $\nu_W(M)=\dim\pr_Z(W)$ and the
fibers of $W\to\pr_Z(W)$ have dimension at most $u$. Hence
\[
       2\dim W-\nu_W(M)\le\dim W+u<h+u=p+q .
\]

Finally, let $X=Z\times\PP^u$ and
$E=K_Z\boxtimes(\OO\oplus\OO(1)^{\oplus s})$. Then $T=\PP_X(E)$
and $M=\OO_{\PP_X(E)}(1)$. By
Proposition~\ref{prop:lp} and the K\"unneth formula,
$H^q(T,\Omega_T^p\otimes M)$ contains as a direct summand
\[
 H^{q-u}(Z,\Omega_Z^{p-u}\otimes K_Z)
            \otimes H^u(\PP^u,K_{\PP^u}).
\]
The second factor is $\CC$. Since $p-u=h-q$ and $q-u=h-p$
are nonnegative and add up to $r$, the first factor contains
\[
 H^0(C,K_C^2)^{\otimes(p-u)}
      \otimes H^1(C,K_C)^{\otimes(q-u)}\ne0,
\]
where an empty tensor product is understood to be $\CC$.
\end{proof}

\begin{example}[A nef bundle of rank two]\label{ex:ranktwo}
Let $C$ be an elliptic curve, let $A$ be a line bundle of positive
degree and take a nontorsion $P\in\Pic^0(C)$. For $\ell\ge1$ put
\[
 \begin{aligned}
 X&=C\times\PP^\ell,\\
 E&=(A\boxtimes\OO)\oplus(P\boxtimes\OO(1)).
 \end{aligned}
\]
Both summands are nef. The tautological $L$ on $Y=\PP_X(E)$
restricts to $P$ on a copy of $C\times\{x\}$ in the section
defined by the second quotient. No positive power of $P$
has a nonzero section, so $L$ is not semiample.

Write $\alpha=c_1(A)$, $\eta=c_1(\OO_{\PP^\ell}(1))$ and
omit pullbacks. Since $P$ is numerically trivial, the projective
bundle formula gives
\[
 \int_Y c_1(L)^{\ell+2}
    =\int_X\sum_{j=0}^{\ell+1}\alpha^j\eta^{\ell+1-j}
    =\deg A>0.
\]
In particular $L$ is big. The first quotient section $S$ has
dimension $\ell+1$ and $\nu_S(L)=1$, so it contributes
$2\ell+1$ to $B(Y,L)$.

To see that this is the maximum, note first that a subvariety
of dimension at most $\ell$ contributes at most $2\ell$.
We claim that every prime divisor $D$
of $Y$ has $\nu_D(L)\ge1$. If $D$ maps to a point of $C$, it is
a fiber over $C$ and contains a fiber of $\pi:Y\to X$ on which
$L$ has degree one. If $g:D\to C$ is dominant, the first
summand induces a nonzero map $g^*A\to L|_D$ unless $D$ is
the second quotient section. Such a map writes $L|_D$ as the
sum of $g^*A$ and an effective divisor. For an ample divisor
$B$ on $D$ we thus have $(L|_D)\cdot B^\ell\ge
g^*A\cdot B^\ell>0$. On the second quotient section
the numerical dimension is $\ell$. Finally $Y$ itself contributes
$\ell+2\le 2\ell+1$. We conclude that
\[
      B_{\ell+1}(Y,L)=B(Y,L)=2\ell+1,\qquad
      \delta_{\numer}(E)=\ell-1.
\]
On the other hand, $H^\ell(X,K_X\otimes E)$ contains
\[
 H^0(C,A)\otimes H^\ell(\PP^\ell,K_{\PP^\ell})\ne0 .
\]
Here $p=\ell+1$ and $q=\ell$, so equality in the numerical
bound cannot give vanishing. Since $n=2$ and
$\delta_{\numer}(E)=\ell-1$, Corollary~\ref{cor:bundle} gives
\[
            H^{\ell+1}(X,K_X\otimes E)=0 .
\]
This also follows from Serre duality, as $H^0(X,E^\vee)=0$.
Varying $\ell$ gives examples for every nonnegative value of
the defect.
\end{example}

\needspace{7\baselineskip}
\medskip
\section*{AI disclosure}

OpenAI's ChatGPT~6.3 proposed the proof of the main theorem
and assisted in drafting the manuscript. The author takes full
responsibility for the contents of this paper, including all
proofs and references.

\clearpage
\raggedbottom

\par\bigskip
\noindent\begin{minipage}{\textwidth}
\footnotesize\raggedright
\paperauthor, School of Mathematical Sciences,\\
University of Science and Technology of China, No.~96 Jinzhai Road,\\
Hefei, Anhui Province, 230026, China; \href{mailto:zhanglinwei@mail.ustc.edu.cn}{zhanglinwei@mail.ustc.edu.cn}.
\end{minipage}\par
\end{document}